\documentclass[reqno]{amsart}

\usepackage{mathrsfs}
\usepackage{amsthm}
\usepackage{amscd}
\usepackage{amsmath}
\usepackage{amssymb}
\usepackage{extarrows}
\usepackage[colorlinks]{hyperref}

\theoremstyle{plain}
\newtheorem{thm}{Theorem}[section]
\newtheorem{prop}[thm]{Proposition}
\newtheorem{lem}[thm]{Lemma}
\newtheorem{cor}[thm]{Corollary}
\newtheorem{clm}[thm]{Claim}

\theoremstyle{remark}

\newcommand{\mbba}{\mathbb{A}}

\newcommand{\mbbc}{\mathbb{C}}
\newcommand{\mbbd}{\mathbb{D}}
\newcommand{\mbbe}{\mathbb{E}}

\newcommand{\mbbp}{\mathbb{P}}

\newcommand{\mbbr}{\mathbb{R}}

\newcommand{\mbbz}{\mathbb{Z}}

\newcommand{\mbfx}{\mathbf{X}}
\newcommand{\mbfy}{\mathbf{Y}}
\newcommand{\mbfz}{\mathbf{Z}}

\newcommand{\mcld}{\mathcal{D}}

\newcommand{\mclf}{\mathcal{F}}

\newcommand{\mclm}{\mathcal{M}}

\newcommand{\mclp}{\mathcal{P}}

\newcommand{\mclw}{\mathcal{W}}
\newcommand{\mclx}{\mathcal{X}}
\newcommand{\mcly}{\mathcal{Y}}

\newcommand{\mscb}{\mathscr{B}}
\newcommand{\mscc}{\mathscr{C}}
\newcommand{\mscd}{\mathscr{D}}

\newcommand{\mscf}{\mathscr{F}}

\newcommand{\msck}{\mathscr{K}}

\newcommand{\hS}{\hat{S}}

\newcommand{\dif}{\:\!\mathrm{d}}

\newcommand{\supp}{\mathrm{supp}}
\newcommand{\ve}{\varepsilon}

\newcommand\Circ{\mathbb{R}/\mathbb{Z}}

\title{Rigidity of analytic coboundaries over an expanding circle system}

\author[B. Gao]{Bing Gao}
\address{Bing Gao: School of Mathematics, Hunan University, Changsha 410082, China}
\email{binggaomath@outlook.com}

\author[R. Gao]{Rui Gao}
\address{Rui Gao: School of Mathematical Sciences, Qufu Normal University, Qufu 273165, China}
\email{gaoruimath@qfnu.edu.cn}

\begin{document}

\maketitle

\begin{abstract}
For a linear expanding map on $\Circ$, we prove a rigidity result on solutions to the cohomological equation. A special case of our result is as  follows: if a real analytic $f:\Circ\to \mbbr$ can be written as a H\"{o}lder coboundary on an invariant compact set of positive topological entropy, then $f$ must be a real analytic coboundary on $\Circ$.
\end{abstract}


\section{Introduction}

Our goal in this note is to reveal a rigidity phenomenon on solving the cohomological equation in hyperbolic dynamics with analytic data, which seems to be new in the literature. For simplicity we shall only work with one of the simplest systems: linear expanding maps over the circle. Let $d\ge 2$ be an integer and let $T:\Circ\circlearrowleft$ be defined by $Tx=dx \mod 1$. Let $\msck_T$ denote the collection of non-empty compact sets $K\subset\Circ$ with $TK=K$. Throughout we shall fix the notations above and aim at proving the following result.

\begin{thm}\label{thm:main}
Let $f:\Circ\to\mbbr$ be real analytic and let $\lambda\in(0,d)$. Suppose that there exists $ K\in\msck_T$ satisfying the following assumptions. 
\begin{itemize}
  \item The topological entropy of $T|_K$ is positive. 
  \item There exists $g:K\to\mbbc$ such that $f=\lambda^{-1}g\circ T-g$ on $K$ and:
  \begin{itemize}
    \item when $\lambda\in (0,1)$, $g$ is bounded on $K$;
    \item when $\lambda\in [1,d)$, $g$ is $\alpha$-H\"{o}lder continuous on $K$ for some $\alpha>\frac{\log \lambda}{\log d}$.
  \end{itemize}
\end{itemize} 
Then there exists a real analytic $\phi:\Circ\to\mbbr$ such that $f=\lambda^{-1}\phi\circ T-\phi$.
\end{thm}

Theorem~\ref{thm:main} was initially motivated by a problem in ergodic optimization raised by Jenkinson (see \cite[Problem~3.12]{Jen06}), as well as its solution given by the second  named author and Shen (see \cite[Main Theorem]{GS24}). Before obtaining Theorem~\ref{thm:main} for every $\lambda\in (0,d)$, we first attempted the special case $\lambda=1$ so as to strengthen the result in \cite[Main Theorem]{GS24} (at least for linear expanding circle maps), and consequently to offer another solution to \cite[Problem~3.12]{Jen06}.  
  
To explain how Theorem~\ref{thm:main} is related to  \cite[Problem~3.12]{Jen06} and \cite[Main Theorem]{GS24}, let us introduce some terminologies for preparation. Let $\mclm$ denote the collection of $T$-invariant Borel probability measures on $\Circ$. Given a continuous $f:\Circ\to \mbbr$, denote
\[
\beta(f):=\sup_{\mu\in\mclm} \int f\dif\mu.
\]
If $\mu\in\mclm$ attains the supremum, then it is called a {\bf maximizing measure} of $f$. As a direct corollary of Theorem~\ref{thm:main} for $\lambda=1$, we can recover \cite[Main Theorem]{GS24} for linear expanding circle maps, which reads as Corollary~\ref{cor:GS} below. Jenkinson \cite[Problem~3.12]{Jen06} asked if a certain positive entropy measure could be the unique maximizing measure of some real analytic function, so Corollary~\ref{cor:GS} provides a negative answer to this question. 

\begin{cor}\label{cor:GS}
  For any real analytic $f:\Circ\to\mbbr$, we have:
\begin{itemize}
  \item either every maximizing measure of $f$ is of zero entropy,
  \item or there exists a real analytic $\phi:\Circ\to\mbbr$ such that $f=\phi\circ T-\phi + const$.
\end{itemize}
\end{cor}

\begin{proof}
 It is well-known that there exists a Lipschitz $g:\Circ\to \mbbr$ such that  $f\le g\circ T - g + \beta(f)$. Suppose that the first alternative in the corollary fails, i.e., $f$ admits a maximizing measure $\mu$ of positive entropy. Then for $K=\supp\mu\in\msck_T$, the topological entropy of $T|_K$ is positive and $f=g\circ T - g+ \beta(f)$ on $K$, so by Theorem~\ref{thm:main} (taking $\lambda=1$), the second alternative in the corollary holds. 
\end{proof}

It is worthy noting that when $\lambda\in [1,d)$, the regularity assumption on $g$ in Theorem~\ref{thm:main} is necessary. For $\lambda\in (1,d)$, this can be seen immediately from the following simple fact: for any Lipschitz $f:\Circ\to\mbbr$, $g:=-\sum_{n=0}^\infty \lambda^{-n}f\circ T^n$ is $\alpha$-H\"{o}lder continuous on $\Circ$ for every $\alpha\in (0,\frac{\log \lambda}{\log d})$, and $f=\lambda^{-1} g\circ T -g$ holds on $\Circ$. For $\lambda=1$, we shall prove the following statement.

\begin{thm}\label{thm:continuous coboundary}
Given a H\"{o}lder continuous $f:\Circ\to\mbbr$ with $\beta(f),\beta(-f)>0$, there exists $K\in\msck_T$ with positive topological entropy and a continuous $g:K\to\mbbr$ such that $f=g\circ T - g$ on $K$.
\end{thm}

The rest of this note is organized as follows. \S~\ref{se:entropy} and \S~\ref{se:main} are devoted to the proof of Theorem~\ref{thm:main}: we first prove a statement for an arbitrary $K\in\msck_T$ of positive topological entropy in \S~\ref{se:entropy}, and then we complete the proof of Theorem~\ref{thm:main} in \S~\ref{se:main}. In \S~\ref{se:c-e} we prove Theorem~\ref{thm:continuous coboundary}.

\section{A proposition for positive entropy systems}\label{se:entropy}

To prove Theorem~\ref{thm:main}, let us fix some conventions and notations for preparation. Firstly, as a measurable dynamical system, $T:\Circ\circlearrowleft$ will be identified with
\begin{equation}\label{eq:interal map}
  x\mapsto dx-\lfloor dx \rfloor, \quad x\in [0,1),
\end{equation}
via the Borel isomorphism $x\mapsto x \mod 1$ from $[0,1)$ to $\Circ$. To label inverse branches of \eqref{eq:interal map}, let us introduce the following notations.
\begin{itemize}
  \item Denote
\[
\mbba:=\{0,1,\dots,d-1\}.
\]
  \item Let $n$ be a positive integer. Given a word $i_1\cdots i_n\in \mbba^n$, define
\begin{equation}\label{eq:cylinder}
  [i_1\cdots i_n] := \Big[\sum_{k=1}^n\frac{i_k}{d^k}, \sum_{k=1}^n\frac{i_k}{d^k}+ \frac{1}{d^n} \Big) \subset [0,1).
\end{equation}
  \item Let $m$ be a positive integer. Given a word $i_{-m}\cdots i_{-1}\in \mbba^m$, define 
\begin{equation}\label{eq:inverse branch}
  \tau_{i_{-m}\cdots i_{-1}}:\mbbr\circlearrowleft, \quad x\mapsto \frac{x + \sum_{k=1}^m i_{-k}d^{k-1}}{d^m};
\end{equation}
Then each inverse branch of the $m$-th iteration of \eqref{eq:interal map} is of the form \eqref{eq:inverse branch}.  Moreover, denote
\begin{equation}\label{eq:distinct leading}
  \mclp_m:=\{(i_{-m}\cdots i_{-1}, j_{-m}\cdots j_{-1})\in (\mbba^m)^2: i_{-1} \ne j_{-1} \}.
\end{equation}
\end{itemize}
Secondly, for $K\in\msck_T$, $K$ will be considered as a Borel subset of $[0,1)$  invariant under \eqref{eq:interal map}, and
let us fix the following notations associated to $K$.
\begin{itemize}
  \item Let $h_K$ denote the topological entropy of $T|_K$. 
  \item Given positive integers $m,n$ and $(\mathbf{i},\mathbf{j})\in \mclp_m$, define
\begin{equation}\label{eq:common future words}
  F(\mathbf{i},\mathbf{j}):=\{x\in K : \tau_{\mathbf{i}}(x)\in K, \tau_{\mathbf{j}}(x)\in K\},
\end{equation}
\begin{equation}\label{eq:common future counts}
  \mclf_n(\mathbf{i},\mathbf{j}) := \{\mathbf{k}\in \mbba^n : [\mathbf{k}]\cap F(\mathbf{i},\mathbf{j}) \ne \emptyset\}.
\end{equation} 
\end{itemize}

The main result in this section is as follows.
\begin{prop}\label{prop:count lower}
Suppose that $h_K>0$. Then for any $\xi>0$ and any $\theta\in (0,1)$, there exists a positive integer $n_1$ such that when $n\ge n_1$ and $1\le m\le \xi n$, the following holds: 
\begin{equation}\label{eq:common future lower}
  \max_{(\mathbf{i},\mathbf{j})\in \mclp_m} \# \mclf_n(\mathbf{i},\mathbf{j}) \ge e^{n\theta h_K}.
\end{equation}
\end{prop}

To prove Proposition~\ref{prop:count lower}, we shall fix an invariant Borel probability measure $\mu$ of $T|_K$ whose measure-theoretic entropy is equal to $h_K$, and relate the left hand side of \eqref{eq:common future lower} to entropy of partitions of $K$ with respect to $\mu$. Let us begin with recalling the notion of entropy.

\subsection{Basic facts about entropy}

Let $(\Omega,\mscf,\mbbp)$ be a probability space, i.e., $(\Omega,\mscf)$ is a measurable space and $\mbbp:\mscf\to [0,1]$ is a probability measure. Random variables in this subsection are defined on $(\Omega,\mscf,\mbbp)$. For a random variable $X$ taking values in a finite set $\mclx$,  its {\bf Shannon entropy} (or simply {\bf entropy}) $H(X)$ is defined by
\[
H(X):= - \sum_{x\in \mclx} \mbbp(X=x) \log \mbbp(X=x), 
\] 
where we always adopt the convention that $0\log 0=0$. The following estimate will be used occasionally:
\[
H(X) \le \log(\#\{x\in\mclx : \mbbp(X=x)>0\}) \le \log(\# \mclx),
\]
where $\# S$ denotes the cardinality of a finite set $S$. For random variables $X_1,\dots,X_n$, let $H(X_1,\dots,X_n)$ denote the Shannon entropy of the random variable $(X_1,\dots,X_n)$. 

Let $X$ and $Y$ be random variables taking values in finite sets $\mclx$ and $\mcly$ respectively. The {\bf conditional probability} $\mbbp(Y=y\mid X=x)$ is defined by
\[
\mbbp(Y=y \mid X=x) : = \left\{
\begin{array}{ccl}
  \frac{\mbbp(X=x, Y=y)}{\mbbp(X=x)} &,& \mbox{if}\ \  \mbbp(X=x)>0 \\
  0 &,& \mbox{if}\ \ \mbbp(X=x) = 0
\end{array}
\right..
\] 
The {\bf conditional entropy} $H(Y\mid X)$ is defined by
\[
H(Y\mid X) := \sum_{x\in\mclx} \mbbp(X=x)\cdot H(Y\mid X=x),
\]
where  
\[
H(Y\mid X=x) := - \sum_{y\in \mcly} \mbbp(Y=y\mid X=x) \log \mbbp(Y=y\mid X=x).  
\]
The {\bf chain rule}  of the Shannon entropy below will be used repeatedly:
\[
H(X,Y) = H(X) + H(Y\mid X).
\]

More generally, given a random variable $Y$ taking values in a finite set $\mcly$ and a sub-$\sigma$-algebra $\mscc$ of $\mscf$, the {\bf conditional entropy} $H(Y\mid \mscc)$ is defined by
\[
H(Y \mid \mscc)=  \mbbe(- \sum_{y\in \mcly} 1_{\{Y=y\}} \log \mbbe(1_{\{Y=y\}}\mid \mscc)).
\]
Here $1_E$ denotes the indicator function of an event $E$, $\mbbe(\cdot)$ means taking expectation, while $\mbbe(\cdot\mid\mscc)$ means taking conditional expectation relative to $\mscc$. Note that $H(Y \mid \mscc)$ is decreasing in $\mscc$: if $\mscd\supset \mscc$ is another sub-$\sigma$-algebra of $\mscf$, then $H(Y \mid \mscc)\ge H(Y \mid \mscd)$. Finally, if $X$ is a random variable taking values in a measurable space $(\mclx,\mscb)$, then let $H(Y \mid X)$ denote the conditional entropy $H(Y \mid \mscc)$, where $\mscc$ is the {\bf $\sigma$-algebra generated by $X$}, i.e., $\mscc=\{X^{-1}(B):B\in\mscb\}$. When $X$ takes values in a finite set, this definition of $H(Y \mid X)$ coincides with the one given in the last paragraph. 

\subsection{Proof of Proposition~\ref{prop:count lower}}

In this subsection, fix $K\in\msck_T$ and an invariant Borel probability measure $\mu$ of $T|_K$ whose measure-theoretic entropy is equal to $h_K$. Recall \eqref{eq:cylinder}, and for every $n\ge 1$, denote
\begin{equation}\label{eq:entropy n-th}
  H_n:=-\sum_{\mathbf{k}\in \mbba^n} \mu([\mathbf{k}])\log\mu([\mathbf{k}]),
\end{equation}
and
\begin{equation}\label{eq:mu words count}
  W_n :=\#\{\mathbf{k} \in \mbba^n : \mu([\mathbf{k}])> 0\}.
\end{equation}
Then we have the following well-known facts:
\[
H_n\le \log W_n, \quad \forall n\ge 1,
\]
and
\begin{equation}\label{eq:sub-addtitive}
  h_K = \inf_{n\ge 1} \frac{H_n}{n} =  \lim_{n\to\infty} \frac{H_n}{n} = \inf_{n\ge 1} \frac{\log W_n}{n} =  \lim_{n\to\infty} \frac{\log W_n}{n}.
\end{equation}

To prove Proposition~\ref{prop:count lower}, we need to define some auxiliary random variables and to give some entropy estimates in Lemma~\ref{lem:joint entropy equal} and Lemma~\ref{lem:joint entropy upper}. Let 
\[
\Omega=\mbba^{\{\dots,-2,-1\}} \times \mbba^{\{\dots,-2,-1\}} \times \mbba^{\{1,2,\dots\}}.
\] 
Let $\mscb_-$ and  $\mscb_+$ denote the Borel $\sigma$-algebras of $\mbba^{\{\dots,-2,-1\}}$ and $\mbba^{\{1,2,\dots\}}$ (both endowed with the infinite product topology) respectively, and let $\mscf=\mscb_-\times \mscb_-\times \mscb_+$ be the Borel $\sigma$-algebra of $\Omega$. Let $\mbfx,\mbfy:\Omega\to \mbba^{\{\dots,-2,-1\}}$ and $\mbfz:\Omega\to \mbba^{\{1,2,\dots\}}$ be the projection maps to the first, second and third coordinates respectively. Write $\mbfx=\cdots X_{-2}X_{-1}$, $\mbfy=\cdots Y_{-2}Y_{-1}$ and $\mbfz=Z_1Z_2\cdots$. Given $m,n\ge 1$, let $\mbfx_m :=X_{-m} \cdots X_{-1} $, $\mbfy_m :=Y_{-m} \cdots Y_{-1} $ and $\mbfz_n:=Z_1 \cdots Z_n$. Then there exists a unique probability measure $\mbbp$ on $(\Omega,\mscf)$ such that the following two properties hold.
\begin{itemize}
  \item The distributions of $(\mbfx,\mbfz)$ and $(\mbfy,\mbfz)$ are identical, and 
\begin{equation}\label{eq:distribution}
  \mbbp(\mbfx_m=\mathbf{x},\mbfz_n=\mathbf{z}) =\mu([\mathbf{x}\mathbf{z}]), \quad \forall m,n\ge 1,  \forall (\mathbf{x},\mathbf{z})\in\mbba^m\times \mbba^n.
\end{equation}
  \item Conditioning on $\mbfz$, $\mbfx$ and $\mbfy$ are independent. That is to say, 
\[
\mbbe(1_{\{\mbfx\in A\}} \cdot 1_{\{\mbfy\in B\}}\mid \mbfz) = \mbbe(1_{\{\mbfx\in A\}}\mid \mbfz) \cdot  \mbbe(1_{\{\mbfy\in B\}}\mid \mbfz), \quad \forall A,B\in\mscb_-,
\]
where $\mbbe(\cdot\mid \mbfz)$ means taking conditional expectation relative to the sub-$\sigma$-algebra of $\mscf$ generated by $\mbfz$.
\end{itemize}

Recall $H_n$ defined in \eqref{eq:entropy n-th}.
\begin{lem}\label{lem:joint entropy equal}
For every $m,n\ge 1$, we have:
  \begin{equation}\label{eq:joint entropy equal}
 H(\mbfx_m ,\mbfy_m,\mbfz_n) \ge  2m h_K  + H_n. 
\end{equation}
\end{lem}

\begin{proof}
Firstly, by the chain rule,
\[
 H(\mbfx_m ,\mbfy_m,\mbfz_n) = H(\mbfz_n) +  H(\mbfx_m ,\mbfy_m \mid \mbfz_n).
\]
Secondly, since the $\sigma$-algebra generated by $\mbfz$ is finer than that by $\mbfz_n$, and since conditioning on $\mbfz$, $\mbfx_m$ and $\mbfy_m$ are independent and identically distributed, we have: 
\[
H(\mbfx_m ,\mbfy_m \mid \mbfz_n) \ge H(\mbfx_m ,\mbfy_m \mid \mbfz) = 2\cdot H(\mbfx_m  \mid \mbfz).
\]
Thirdly, from \eqref{eq:distribution} we know that $H(\mbfz_n)=H_n$ and $H(\mbfx_m  \mid \mbfz)=mh_K$, while in the latter equality we also applied Kolmogorov-Sinai theorem. The conclusion follows from the three facts directly.
\end{proof}

Recall  $\mclf_n(\mathbf{i},\mathbf{j})$ defined in \eqref{eq:common future counts} and $W_n$ defined in \eqref{eq:mu words count}.
\begin{lem}\label{lem:joint entropy upper}
For every $m,n\ge 1$, we have:
\begin{equation}\label{eq:joint entropy upper}
H(\mbfx_m ,\mbfy_m,\mbfz_n) \le 2H_m + q_*\cdot L_{m,n}  + (1-q_*)\log W_n,
\end{equation}
where 
\[
q_*:=\mbbp(X_{-1}\ne Y_{-1}),
\]
 and 
\[
L_{m,n}:=\log\max_{(\mathbf{i},\mathbf{j})\in\mclp_m} \#\mclf_n(\mathbf{i},\mathbf{j}).
\]
\end{lem}
\begin{proof}
By the chain rule,
\begin{equation}\label{eq:joint entropy second}
  H(\mbfx_m ,\mbfy_m,\mbfz_n) = H(\mbfx_m ,\mbfy_m) + H(\mbfz_n \mid \mbfx_m ,\mbfy_m).
\end{equation}
For the first summand on the right hand side, we have:
\begin{equation}\label{eq:entropy X_m Y_m}
  H(\mbfx_m ,\mbfy_m) \le H(\mbfx_m ) + H(\mbfy_m) = 2H_m.
\end{equation}
For the second one, we have:
\[
 H(\mbfz_n \mid \mbfx_m ,\mbfy_m) = \sum_{(\mathbf{x},\mathbf{y})\in (\mbba^m)^2} \mbbp(\mbfx_m  =\mathbf{x}, \mbfy_m =\mathbf{y}) \cdot H(\mbfz_n \mid \mbfx_m  =\mathbf{x}, \mbfy_m =\mathbf{y}).
\]
Also note that 
\[
\#\{\mathbf{z}\in\mbba^n : \mbbp (\mbfz_n = \mathbf{z} \mid \mbfx_m  =\mathbf{x}, \mbfy_m =\mathbf{y}) >0 \} \le \left\{
\begin{array}{ccc}
\#\mclf_n(\mathbf{x},\mathbf{y})  &,& (\mathbf{x},\mathbf{y})\in\mclp_m \\
W_n &,& (\mathbf{x},\mathbf{y})\notin\mclp_m
\end{array}
\right..
\]
Therefore, we have:
\[
H(\mbfz_n \mid \mbfx_m  =\mathbf{x}, \mbfy_m =\mathbf{y}) \le\left\{
\begin{array}{ccc}
  L_{m,n}  &,& (\mathbf{x},\mathbf{y})\in\mclp_m \\
   \log W_n &,& (\mathbf{x},\mathbf{y})\notin\mclp_m
\end{array}
\right..
\]
This, together with 
\[
q_*=\sum_{(\mathbf{x},\mathbf{y})\in\mclp_m} \mbbp(\mbfx_m  =\mathbf{x}, \mbfy_m =\mathbf{y}), 
\]
implies that 
\[
H(\mbfz_n \mid \mbfx_m ,\mbfy_m) \le q_* \cdot L_{m,n}  + (1-q_*)\log W_n.
\]
Combining this with \eqref{eq:joint entropy second} and \eqref{eq:entropy X_m Y_m}, \eqref{eq:joint entropy upper} follows.
\end{proof}

The following is another building block for the proof of Proposition~\ref{prop:count lower}. 
\begin{lem}\label{lem:positive entropy}
 If $h_K>0$, then $q_*>0$.
\end{lem}

\begin{proof}
Given $i\in\mbba$, define 
\[
p_i:=\mbbe(1_{\{X_{-1}=i\}}\mid \mbfz) = \mbbe(1_{\{Y_{-1}=i\}}\mid \mbfz).
\]
Since
\[
\mbbe( - \sum_{i\in\mbba} p_i\log p_i ) = H(X_{-1}\mid \mbfz) =h_K>0,
\]
there exists $j\in\mbba$ such that $\mbbp(p_j\in (0,1))>0$, and hence
\[
\sum_{i\in\mbba} \mbbe( p_i^2) < \sum_{i\in\mbba} \mbbe( p_i) =1. 
\] 
On the other hand, note that 
\[
\mbbe(1_{\{X_{-1} = Y_{-1}\}}\mid \mbfz) =  \sum_{i\in\mbba} \mbbe(1_{\{X_{-1}=i\}}\cdot 1_{\{Y_{-1}=i\}} \mid \mbfz)  = \sum_{i\in\mbba} p_i^2,
\]
where the latter equality is because $X_{-1}$ and $Y_{-1}$ are independent conditioning on $\mbfz$. It follows that 
\[
\mbbp(X_{-1} = Y_{-1}) = \mbbe \Big( \sum_{i\in\mbba} p_i^2 \Big) < 1,
\]
as desired.
\end{proof}

Now we are ready to prove Proposition~\ref{prop:count lower}.

\begin{proof}[Proof of Proposition~\ref{prop:count lower}]
 Combining  \eqref{eq:joint entropy equal}  with \eqref{eq:joint entropy upper} yields that
\[
q_*\cdot L_{m,n} \ge 2 (mh_K-H_m) + H_n -  (1-q_*)\log W_n, \quad\forall m,n\ge 1.  
\]
To complete the proof, fix $\xi>0$ and $\theta\in (0,1)$ below. Given $\ve>0$, by \eqref{eq:sub-addtitive}, there exists $N_\ve\ge 1$ such that 
\[
H_k,\log W_k \in [kh_K,(1+\ve)kh_K), \quad \forall k\ge N_\ve.
\]
It follows that
\[
q_*\cdot L_{m,n}  \ge n(q_* - \ve)h_K - 2(H_m-mh_K), \quad \forall m\ge 1,  \forall n\ge N_\ve. 
\]
Take $C_\ve>0$ such that 
\[
H_m-mh_K \le C_\ve\cdot \ve h_K,\quad \forall 1\le m \le N_\ve.
\] 
Then we have:
\[
q_*\cdot L_{m,n}  \ge n\big(q_*- (1+2\xi)\ve\big)h_K, \quad \forall n\ge \max\{N_\ve, C_\ve/\xi\}, \forall 1\le m\le \xi n. 
\]
Since $q_*>0$, choosing $\ve$ small enough and then taking $n_1$ large, \eqref{eq:common future lower} follows.
\end{proof}

\section{Proof of Theorem~\ref{thm:main}}\label{se:main}

In this section we prove Theorem~\ref{thm:main}. The main step is to prove Claim~\ref{clm:count upper} below under the additional (absurd) assumption (A). 
Once this is done, we shall see that the conclusion in Claim~\ref{clm:count upper} conflicts with Proposition~\ref{prop:count lower}, so assumption (A) cannot hold and Theorem~\ref{thm:main} will follow immediately.

\begin{clm}\label{clm:count upper}
Under the settings of Theorem~\ref{thm:main}, if we further assume that 
\begin{itemize}
  \item [(A)] there is no real analytic $\psi:\Circ\to\mbbr$ satisfying $f=\lambda^{-1}\psi\circ T-\psi + const$,
\end{itemize}
then there exists $\xi_0>0$ such that the following statement holds. Given $\xi\in (0,\xi_0)$ and $\theta\in (1-\xi/\xi_0,1)$,
there exists a positive integer $n_2$ such that when $n\ge n_2$ and  $m\ge \xi n$, we have:
\begin{equation}\label{eq:common future upper}
  \max_{(\mathbf{i},\mathbf{j})\in \mclp_m}\# \mclf_n(\mathbf{i},\mathbf{j}) < e^{n\theta h_K}.
\end{equation}
\end{clm}

A key ingredient in proving Claim~\ref{clm:count upper} is Lemma~\ref{lem:non-flat G}. To prove Lemma~\ref{lem:non-flat G}, we need Lemma~\ref{lem:non-flat} below for preparation. In the following for a function $h:E\to\mbbc$, denote $\|h\|_E:=\sup_{x\in E}|h(x)|$. For $a\in\mbbc$ and $r>0$, denote $\mbbd(a,r)=\{z\in\mbbc : |z-a|<r\}$. 

\begin{lem}\label{lem:non-flat}
Given $M>\delta>0$, there exist $\ell_0\ge 1$ and $\ve_0>0$ such that for every holomorphic function $h:\mbbd(0,5)\to\mbbc$ satisfying 
\[
\|h-h(0)\|_{\mbbd(0,5)}\le M \quad\text{and}\quad  \|h-h(0)\|_{\mbbd(0,1)} \ge \delta, 
\] 
the following two statements hold.
\begin{itemize}
  \item [(i)] The number of zeros (counted with multiplicity) of $h'$ in $\mbbd(0,1)$ is bounded by $\ell_0$. 
  \item [(ii)] For every $\ve\in(0,\ve_0)$, we have:
\[
|\{x\in (-1,1): |h(x)|\le \ve \}| \le \ve^{1/\ell_0}.
\]
\end{itemize}

\end{lem}

\begin{proof}
(i). From $\|h-h(0)\|_{\mbbd(0,5)}\le M$ and Cauchy's estimate we know that $\|h'\|_{\mbbd(0,4)}\le M$. From $\|h-h(0)\|_{\mbbd(0,1)}\ge \delta$ we know that there exists $a\in \mbbd(0,1)$ such that $|h'(a)|\ge \delta$. Choose $r\in (5/2,3)$ such that $h'$ has no zero on the circle $\{z\in\mbbc:|z-a|=r\}\subset \mbbd(0,4)$. Applying Jensen's formula to $h'$ on this circle yields that:
\[
\log M -\log \delta\ge \frac{1}{2\pi}\int_0^{2\pi} \log|h'(a+re^{\sqrt{-1}\cdot\theta})|\dif \theta - \log|h'(a)| = \sum_z \log\frac{r}{|z-a|},
\]
where the sum runs over zeros of $h'$ in $\mbbd(a,r)$, counted with multiplicity. Since $\mbbd(a,r)\supset\mbbd(0,1)$ and since $\frac{r}{|z-a|}>\frac{5}{4}$ when $z\in\mbbd(0,1)$, assertion (i) follows.

(ii). If $|h(0)|\ge 2M$, then $|h|\ge M>0$ and there is nothing to prove, so let us assume that $|h(0)|\le 2M$, and hence $\|h\|_{\mbbd(0,5)}\le 3M$.

Since $\|h-h(0)\|_{\mbbd(0,1)}\ge \delta$, there exists $b\in\mbbc$ with $|b|\le 1$ such that $|h(b)|\ge \delta/2$. Arguing as in the preceding paragraph, 
choosing $r\in (7/2,4)$ such that $h$ has no zero on the circle $\{z\in\mbbc : |z-b|=r\}\subset \mbbd(0,5)$ and then applying Jensen's formula to $h$ on this circle, we have: the number of zeros (counted with multiplicity) of $h$ on $\mbbd(b,3)$ is bounded by some positive integer $m_0$ dependent only on $M$ and $\delta$. Let $c_1,\dots,c_m$ denote all the zeros of $h$ in $\mbbd(b,3)$ counted with multiplicity and take $p(z)=\prod_{k=1}^m(z-c_k)$; here $0\le m\le m_0$ and we mean $p=1$ when $m=0$.  Due to the choice of $p$, there exists a unique holomorphic function $q$ on $\mbbd(0,5)$ such that $h=pq$ and $q$ has no zero in $\mbbd(b,3)$. Moreover, by the maximum modulus principle, 
\[
\|q\|_{\mbbd(0,5)} \le \frac{\|h\|_{\mbbd(0,5)}}{\inf\{|p(z)|:|z|=5\} } \le 3M.
\]
Also note that
\begin{equation}\label{eq:Harnack lower}
  |q(b)| = \frac{|h(b)|}{|p(b)|}\ge \frac{\delta}{2\cdot 3^{m_0}}.
\end{equation}

To proceed, we claim that there exists $\gamma>0$ dependent only on $M,\delta$ and $m_0$ such that $|q|\ge \gamma$ on $\mbbd(0,1)$.  Since $q$ has no zero on $\mbbd(b,3)$, $u:=\log\frac{4M}{|q|}$ is a positive harmonic function on $\mbbd(b,3)$, so by Harnack's inequality, we have:
\[
\log\frac{4M}{|q(z)|}= u(z) \le \frac{3+|z-b|}{3-|z-b|} \cdot  u(b) \le 5\cdot\log\frac{4M}{|q(b)|}, \quad \forall z\in \mbbd(0,1).
\]
Then the claim follows from the inequality above and \eqref{eq:Harnack lower}. 

Now given $\ve>0$, let us estimate the size of $\{x\in(-1,1):|h(x)|\le \ve \}$. If $m=0$, then this set is empty when $\ve<\gamma$. If $m\ge 1$, then $|h(x)|\le\ve$ implies that there exists $1\le k\le m$ such that $|x-c_k|\le (\ve/\gamma)^{1/m}$, and hence
\[
|\{x\in(-1,1):|h(x)|\le \ve \}|\le \sum_{k=1}^m |\{x\in(-1,1):|x-c_k|\le (\ve/\gamma)^{1/m}\}| \le  2m(\ve/\gamma)^{1/m}. 
\]
Since $m\le m_0$, assertion (ii) follows by taking $\ell_0>m_0$ and $\ve_0$ small enough.
\end{proof}

In the rest of this section, fix $\lambda\in(0,d)$ and a real analytic $f:\Circ\to\mbbr$, and consider $f$ as a $1$-periodic function defined on $\mbbr$. Recall the notations introduced in \eqref{eq:inverse branch} and \eqref{eq:distinct leading}. Given either a finite word $\mathbf{i}= i_{-m}\cdots i_{-1} \in\mbba^m$ (denote $|\mathbf{i}|=m$) or an infinite word $\mathbf{i}=\cdots i_{-2}i_{-1} \in\mbba^{\{\dots, -2,-1\}}$ (denote $|\mathbf{i}|=\infty$) ,  define
\[
G_{\mathbf{i}}:= \sum_{k=1}^{|\mathbf{i}|} \lambda^k \big( f\circ\tau_{i_{-k}\cdots i_{-1}} - f\circ\tau_{i_{-k}\cdots i_{-1}} (0) \big),
\]
which is a real analytic function on $\mbbr$; when $|\mathbf{i}|=\infty$, the absolute convergence of the series above is guaranteed by $\lambda\in (0,d)$.

\begin{lem}\label{lem:non-flat G}
Suppose that $f$ and $\lambda$ satisfy (A) in Claim~\ref{clm:count upper}. Then there exist positive integers $\ell,m_1$ and $\eta,\ve_1>0$ such that the following two properties hold for any $(\mathbf{i},\mathbf{j})\in \cup_{m=m_1}^\infty \mclp_m$.
\begin{itemize}
  \item [(i)] $(G_{\mathbf{i}}-G_{\mathbf{j}})'$ has at most $\ell-1$ distinct zeros in $(0,1)$.
  \item [(ii)] For every $\ve\in (0,\ve_1)$ and every $c\in\mbbr$, we have:
\[
|\{x\in (0,1) : |G_{\mathbf{i}}(x)-G_{\mathbf{j}}(x) - c|\le \ve\}| \le \ve^{2\eta}.
\]  
\end{itemize} 

\end{lem}

\begin{proof}
Fix $0<r\le 1$ such that $f:\mbbr\to\mbbc$ can be extended to a $1$-periodic holomorphic function on
\[
S_r:=\{x + \sqrt{-1}\cdot y: x\in \mathbb{R}, y\in (-5r,5r)\},
\]
with $f'$ bounded on $S_r$ additionally. Then for every word $\mathbf{i}$, $G_{\mathbf{i}}$ can be naturally considered as a holomorphic function on $S_r$, and
\begin{equation}\label{eq:G diff}
  |G_{\mathbf{i}}(z) - G_{\mathbf{i}}(w)|\le \frac{\lambda}{d-\lambda}\cdot \|f'\|_{S_r}\cdot|z-w|, \quad \forall z,w\in S_r.
\end{equation}
Recall $\mclp_m$ introduced in \eqref{eq:distinct leading} for $m=1,2,\dots$, and denote
\[
\mclp_\infty:=\{(\cdots i_{-2} i_{-1},\cdots j_{-2}j_{-1}) \in(\mbba^{\{\dots,-2,-1\}})^2: i_{-1} \ne j_{-1} \}.
\]
For every $(\mathbf{i},\mathbf{j})\in \cup_{1\le m\le \infty}\mclp_m$, denote $\Delta_{\mathbf{i},\mathbf{j}}:=G_{\mathbf{i}}-G_{\mathbf{j}}$. For $m=1,2,\dots,\infty$, denote $\mcld_m:=\{\Delta_{\mathbf{i},\mathbf{j}}: (\mathbf{i},\mathbf{j})\in \mclp_m\}$. 
Take $M=\frac{10\lambda r}{d-\lambda}\cdot \|f'\|_{S_r}$. Then by \eqref{eq:G diff},

\begin{equation}\label{eq:Delta upper}
\|\Delta-\Delta(a)\|_{\mbbd(a,5r)} \le M, \quad \forall \Delta\in \cup_{1\le m\le \infty}\mcld_m, \forall a\in\mbbr.
\end{equation}
On the other hand, by ``(i)$\Rightarrow$(iii)" in \cite[Theorem~2.1]{GS24} and Equation~(2) there, (A) in Claim~\ref{clm:count upper} implies that $\Delta_{\mathbf{i},\mathbf{j}}$ is not identically zero for any $(\mathbf{i},\mathbf{j})\in\mclp_\infty$. Equip $\mbba^{\{\dots,-2,-1\}}$ with the usual infinite product topology, so $\mclp_\infty$ is a compact subset of $(\mbba^{\{\dots,-2,-1\}})^2$. Then 
\[
((\mathbf{i},\mathbf{j}),a) \mapsto \|\Delta_{\mathbf{i},\mathbf{j}}-\Delta_{\mathbf{i},\mathbf{j}}(a)\|_{\mbbd(a,r)}
\]
defines a positive continuous function on $\mclp_\infty\times \mbbr$, so by compactness, there exists $\delta\in (0,M)$ such that 
\begin{equation}\label{eq:infty_lower}
  \|D-D(a)\|_{\mbbd(a,r)}\ge 2\delta, \quad \forall D\in \mcld_\infty, \forall a\in [0,1].
\end{equation}

To proceed, given $m=1,2,\dots$, note that by the definition of $G_{\bullet}$, for any $\mathbf{i}\in\mbba^m$, any $\mathbf{i}'\in \mbba^{\{\dots,-2,-1\}}$ and any $z,w\in S_r$, we have:
\[
|(G_{\mathbf{i}}(z) - G_{\mathbf{i}}(w)) - (G_{\mathbf{i}'\mathbf{i}}(z) - G_{\mathbf{i}'\mathbf{i}}(w))| \le \frac{(\lambda/d)^{m+1}}{1-\lambda/d}\cdot \|f'\|_{S_r}\cdot|z-w|.
\]
It follows that for  any $\Delta\in \mcld_m$, there exists $D\in \mcld_\infty$ such that
\begin{equation}\label{eq:infty_approx_finite}
|(\Delta(z)-\Delta(w)) -(D(z)-D(w))| \le \frac{2\cdot (\lambda/d)^{m+1}}{1-\lambda/d}\cdot\|f'\|_{S_r}\cdot|z-w|.
\end{equation}
Take $m_1\ge 1$ such that $\frac{10 (\lambda/d)^{m_1+1}r}{1-\lambda/d}\cdot\|f'\|_{S_r}\le \delta$ holds. Then combining \eqref{eq:infty_lower} with \eqref{eq:infty_approx_finite} yields that
\begin{equation}\label{eq:Delta lower}
   \|\Delta-\Delta(a)\|_{\mbbd(a,r)}\ge \delta, \quad \forall \Delta\in \cup_{m=m_1}^\infty \mcld_m, \forall a\in [0,1].
\end{equation}
Now for our choice of $M$ and $\delta$, let $\ell_0$ and $\ve_0$ be as given in Lemma~\ref{lem:non-flat}. Then for any $\Delta\in \cup_{m=m_1}^\infty \mcld_m$, any $a\in [0,1]$ and any $c\in\mbbr$, thanks to \eqref{eq:Delta upper} and \eqref{eq:Delta lower}, 
Lemma~\ref{lem:non-flat} is applicable to $h(z)=\Delta(a+rz)-c$, which leads to the following two statements.
\begin{itemize}
  \item The number of distinct zeros of $\Delta'$ in $(a-r,a+r)$ is bounded by $\ell_0$.
  \item For every $\ve\in (0,\ve_0)$, we have:
\end{itemize}
\[
|\{x\in (a-r,a+r): |\Delta(x) - c|\le \ve \}|= r\cdot|\{ x\in (-1,1): |h(x)|\le \ve\}| \le \ve^{1/\ell_0}.
\] 
Then the conclusion follows by choosing $\ell$ large and $\ve_1$ small accordingly. 
\end{proof}

Now we are ready to prove Claim~\ref{clm:count upper} and Theorem~\ref{thm:main}.

\begin{proof}[Proof of Claim~\ref{clm:count upper}]
As in the last section, $K$ will be identified with a subset of $[0,1)$ invariant under \eqref{eq:interal map}. Let $g:K\to\mbbr$ be as given in Theorem~\ref{thm:main}, and fix $\alpha\in [0,1)$ such that the following hold:
\begin{itemize}
  \item when $\lambda\in (0,1)$, $\alpha=0$;
  \item when $\lambda\in [1,d)$, $\alpha>\frac{\log\lambda}{\log d}$ and $g$ is $\alpha$-H\"{o}lder continuous on $K$.
\end{itemize}
Let $\ell,m_1$ and $\eta$ be as given in Lemma~\ref{lem:non-flat G}, and take 
\[
\tilde{\lambda}:=d^{-\alpha}\lambda \in (0,1), \quad \xi_0:=\frac{\log d}{\eta\log\tilde{\lambda}^{-1}}>0 .
\] 
Given $m\ge 1$ and $(\mathbf{i},\mathbf{j})\in\mclp_m$, to estimate the cardinality of $\mclf_n(\mathbf{i},\mathbf{j})$ defined in \eqref{eq:common future counts} for large $n$, let us analyze the size of $F(\mathbf{i},\mathbf{j})$ defined in \eqref{eq:common future words} first. To this end, we may assume that $F(\mathbf{i},\mathbf{j})\ne\emptyset$ and fix an arbitrary $x_0\in F(\mathbf{i},\mathbf{j})$. If $x\in F(\mathbf{i},\mathbf{j})$, then $\tau_{\mathbf{i}}(x),\tau_{\mathbf{j}}(x)\in K$. Since $f=\lambda^{-1}g\circ T-g$ on $K$, we have: 
\[
G_{\star}(x) - G_{\star}(x_0) = \big( g(x) - g(x_0) \big)- \lambda^m \big(  g(\tau_{\star}x) - g(\tau_{\star}x_0) \big) , \quad\star\in \{\mathbf{i},\mathbf{j}\}.
\]
Due to the choice of $\alpha$, there exists $C_0>0$ independent of $m,n,(\mathbf{i},\mathbf{j})$ and $x$ such that the following holds:
\begin{equation}\label{eq:remark on g}
  |g(\tau_{\star}x) - g(\tau_{\star}x_0)|\le C_0\cdot d^{-m\alpha}, \quad\star\in \{\mathbf{i},\mathbf{j}\}.
\end{equation}
%
It follows that
\[
|G_{\mathbf{i}}(x) - G_{\mathbf{j}}(x) - c |\le 2C_0 \tilde{\lambda}^m, \quad \forall x\in F(\mathbf{i},\mathbf{j}),
\]
where $c:=G_{\mathbf{i}}(x_0)-G_{\mathbf{j}}(x_0)$. That is to say,
\[
F(\mathbf{i},\mathbf{j})\subset F^*(\mathbf{i},\mathbf{j}) \quad\mbox{for}\quad F^*(\mathbf{i},\mathbf{j}) :=\{x\in [0,1):|G_{\mathbf{i}}(x) - G_{\mathbf{j}}(x) - c|\le 2C_0 \tilde{\lambda}^m\}.
\]
Now suppose $m\ge m_1$. By Lemma~\ref{lem:non-flat G}~(i), $F^*(\mathbf{i},\mathbf{j})$ can be written as a union of at most $\ell$ intervals. By Lemma~\ref{lem:non-flat G}~(ii), there exists $m_2\ge m_1$ such that 
\[
|F^*(\mathbf{i},\mathbf{j})| \le \tilde{\lambda}^{\eta m}, \quad \forall m\ge m_2, \forall (\mathbf{i},\mathbf{j})\in\mclp_m.
\]
Since $F(\mathbf{i},\mathbf{j})\subset F^*(\mathbf{i},\mathbf{j})$, it follows that $F(\mathbf{i},\mathbf{j})$ can be covered by at most $\ell$ intervals, each of which has length not exceeding $\tilde{\lambda}^{\eta m}$. Then for $m':=\lfloor m/\xi_0\rfloor$, $d^{-m'}\ge \tilde{\lambda}^{\eta m}$, and hence
\[
\#\mclf_n(\mathbf{i},\mathbf{j}) \le \#\mclf_{m'}(\mathbf{i},\mathbf{j}) \le  3 \ell, \quad  \forall m\ge m_2, \forall (\mathbf{i},\mathbf{j})\in\mclp_m, \forall 1\le n\le m'.
\]
On the other hand, when $n>m'$, by the definition of $\mclf_n(\mathbf{i},\mathbf{j})$,  $k_1\cdots k_n \in \mclf_n(\mathbf{i},\mathbf{j})$ implies that $k_1\cdots k_{m'}\in \mclf_{m'}(\mathbf{i},\mathbf{j})$ and $[k_{m'+1}\cdots k_n]\cap K\ne\emptyset$, and hence
\[
\#\mclf_n(\mathbf{i},\mathbf{j}) \le \#\mclf_{m'}(\mathbf{i},\mathbf{j})\cdot \# \mclw_{n-m'} \le 3\ell \cdot \# \mclw_{n-m'}.
\]
Here 
\[
\mclw_q:=\{\mathbf{k}\in\mbba^q: [\mathbf{k}]\cap K \ne \emptyset\}, \quad \forall q\ge 1.
\]

Now fixing $\xi\in(0,\xi_0)$, suppose that $n$ is large enough and $m\ge \xi n$, so both $m\ge m_2$ and $n-m'\le \lfloor(1-\xi/\xi_0)n\rfloor+1$ hold. Then according to the discussion in the last paragraph, we have:
\[
\max_{(\mathbf{i},\mathbf{j})\in \mclp_m}\#\mclf_n(\mathbf{i},\mathbf{j}) \le 3\ell \cdot \left\{
\begin{array}{ccc}
  1 &,& \mbox{if}\ \  n\le m/\xi_0  \\
\# \mclw_{\lfloor(1-\xi/\xi_0)n\rfloor+1} &,& \mbox{if}\ \  n> m/\xi_0
\end{array}
\right..
\]
Since $\frac{1}{q}\log\# \mclw_q\to h_K>0$ as $q\to\infty$, the conclusion follows by taking $n_2$ large.
\end{proof}

\begin{proof}[Proof of Theorem~\ref{thm:main}]
Let us first show that assumption (A) in Claim~\ref{clm:count upper} cannot hold by reduction to absurdity. If it holds, then for a fixed $\theta\in (2/3,1)$, by Claim~\ref{clm:count upper}, \eqref{eq:common future upper} holds for any sufficiently large $n$ and any $m\ge \xi_0 n/3$. However, by Proposition~\ref{prop:count lower}, \eqref{eq:common future upper} fails provided that $n$ is sufficiently large and $1\le m\le \xi_0 n/2$. This contradiction implies that (A) cannot hold. 

Now we know that there exists a real analytic $\psi:\mbbr/\mbbz\to\mbbr$ and $c\in\mbbr$ such that $f=\lambda^{-1}\psi\circ T-\psi + c$ holds. If $\lambda\ne 1$, it follows that $f=\lambda^{-1}\phi\circ T-\phi$ for $\phi=\psi-\frac{\lambda c}{\lambda-1}$; if $\lambda=1$, then $\psi\circ T-\psi + c=g\circ T- g$ on $K$ implies that  $c=0$. 
\end{proof}

\section{Proof of Theorem~\ref{thm:continuous coboundary}}\label{se:c-e}

This section is devoted to the proof of Theorem~\ref{thm:continuous coboundary}. We shall fix a H\"{o}lder continuous $f:\Circ\to\mbbr$ and consider the skew-product system
\[
T_f:  \Circ \times \mbbr\circlearrowleft, \quad (x,y)\mapsto (Tx, y+ f(x)),
\]
and let $\pi:\Circ\times \mbbr\to \Circ$ denote the projection to the first coordinate. To prove Theorem~\ref{thm:continuous coboundary}, our basic strategy is to construct a minimal $T_f$-invariant compact set $M_f$ of positive topological entropy and then apply Lemma~\ref{lem:graph} below. This lemma follows directly from the proof of the Gottschalk-Hedlund Theorem (see \cite[14.11~Theorem]{GH55} and the proof there), but let us provide a self-contained proof for completeness.

\begin{lem}\label{lem:graph}
  If $M\subset\Circ\times \mbbr$ is a minimal $T_f$-invariant compact set, then $\pi:M\to \pi(M)$ is injective. As a result, $h_{\mathrm{top}}(T_f|_M)=h_{\mathrm{top}}(T|_{\pi(M)})$, and there exists a continuous $g:\pi(M)\to\mbbr$ such that $f=g\circ T- g$ on $\pi(M)$.   
\end{lem}

\begin{proof}
 Let us first show that $\pi:M\to\pi(M)$ is injective. To see this, given $c\in\mbbr$, denote $M_c:=\{(x,y+c):(x,y)\in M\}$, and it suffices to show that $M_c\cap M=\emptyset$ unless $c=0$. If $M_c\cap M\ne\emptyset$ for some $c\in\mbbr$, then $M_c\cap M$ is a non-empty $T_f$-invariant compact subset of $M$, and this forces $M_c=M$. It follows that $M_{nc}=M$ for any $n\in\mbbz$, so by the compactness of $M$, we conclude that $c=0$.
 
Since the continuous map $\pi:M\to \pi(M)$ is injective and since $M$ is compact, it is a homeomorphism, and hence it gives a topological conjugacy between the two systems $T_f:M\circlearrowleft$ and $T:\pi(M)\circlearrowleft$. As a result, $h_{\mathrm{top}}(T_f|_M)=h_{\mathrm{top}}(T|_{\pi(M)})$. On the other hand, since $\pi:M\to \pi(M)$ is a homeomorphism, there exists a unique continuous function $g:\pi(M)\to\mbbr$ such that $M=\{(x,g(x)): x\in \pi(M)\}$. Then 
\[
(Tx, g(Tx)) = T_f(x,g(x))= (Tx, g(x) + f(x)), \quad \forall x\in \pi(M).
\]
That is to say, $f=g\circ T- g$ on $\pi(M)$. 
\end{proof}

To obtain the desired $M_f$, we need to consider the natural extension of some iteration of $T_f$ and construct an invariant compact subset of it (essentially $\Sigma$ in Lemma~\ref{lem:coding}) in advance. It will be more convenient to work on $[0,1]$ instead of $\Circ$, so from now on let us consider $f$ as a H\"{o}lder continuous function on $[0,1]$, and let $\|\cdot\|$ denote the supremum norm of a continuous function on $[0,1]$. Recall \eqref{eq:inverse branch}. 
Given a positive integer $m$ and $\mathbf{i}=i_{-m}\cdots i_{-1}\in \mbba^m$, define
\[
F_{\mathbf{i}}:= \sum_{k=1}^m f\circ \tau_{i_{-k}\cdots i_{-1}},
\]
so $F_{\mathbf{i}}$ is (H\"{o}lder) continuous on $[0,1]$ and $\|F_{\mathbf{i}}\|\le m\|f\|$.
\begin{lem}\label{lem:backward}
  There exist  an integer $m_f\ge 3$ and $\mathbf{j}_\pm\in \mbba^{m_f-2}$ such that the following holds:
\[
F_{\mathbf{i}\mathbf{j}_-}(x)<0<F_{\mathbf{i}\mathbf{j}_+}(x), \quad\forall x\in[0,1],\forall\mathbf{i}\in\mbba^2.
\]
\end{lem}

\begin{proof}
 Since $f$ is  H\"{o}lder continuous on $[0,1]$, there exists  $C_f>0$ such that 
\[
|F_{\mathbf{i}}(x_1) - F_{\mathbf{i}}(x_2)| \le C_f, \quad \forall x_1,x_2\in [0,1], \forall \mathbf{i}\in\cup_{m=1}^\infty \mbba^m.
\]
Since $\beta(f),\beta(-f)>0$, there exist $m_f\ge 3$, $\mathbf{j}_\pm\in \mbba^{m_f-2}$ and $x_\pm\in [0,1]$ such that
\[
F_{\mathbf{j}_-}(x_-)  +  (C_f + 2\|f\|) < 0 < F_{\mathbf{j}_+}(x_+) - (C_f + 2\|f\|).
\]
The conclusion follows from the two displayed lines above.
\end{proof}

Given a positive integer $m$ and $\mathbf{i}\in \mbba^m$, define
\[
S_{\mathbf{i}}: [0,1]\times\mbbr\circlearrowleft, \quad (x,y)\mapsto (\tau_{\mathbf{i}}x, y-F_{\mathbf{i}}(x)),
\]
which can be roughly considered as an inverse branch of $T_f^m$. Denote 
\[
R_f:=[0,1]\times [-m_f\|f\|, m_f\|f\|].
\]

\begin{lem}\label{lem:code block}
For $i\in\{0,1\}$, let
\[
P_i = \{ \big(w, z\big) \in R_f^2 : \exists\mathbf{j}\in \{\mathbf{j}_+,\mathbf{j}_-\} \mbox{ such that } w=S_{i0\mathbf{j}}(z)\}.
\] 
Then $P_i$ is compact, and for every $z\in  R_f$, there exists $z'\in R_f$ such that $(z',z)\in P_i$. Moreover, $P_0\cap P_1=\emptyset$.
\end{lem}
\begin{proof}
Fix $i\in\{0,1\}$. The compactness of $P_i$ is evident. Given $z=(x,y)\in R_f$, if $y>0$, take $\mathbf{j}=\mathbf{j}_+$; otherwise, take $\mathbf{j}=\mathbf{j}_-$. Then by Lemma~\ref{lem:backward}, $|y-F_{i0\mathbf{j}}(x)|\le m_f\|f\|$, so $w:=S_{i0\mathbf{j}}(z)\in R_f$ and hence $(w,z)\in P_i$. Finally, $P_0\cap P_1=\emptyset$ holds because $\tau_{00}([0,1])\cap \tau_{10}([0,1])=\emptyset$.
\end{proof}

\begin{lem}\label{lem:coding}
Let $\hat{\sigma}:R_f^{\mbbz}\circlearrowleft$ be the left-shift. Define
\[
\Sigma:=\{(z_n)_{n\in\mbbz}\in R_f^{\mbbz}: (z_{n-1},z_n)\in P_0\cup P_1, \forall n\in\mbbz\}.
\] 
Then $\Sigma$ is a non-empty $\hat{\sigma}$-invariant compact subset of $R_f^{\mbbz}$. Define $\rho:\Sigma\to \{0,1\}^\mbbz$ as follows: 
\[
\rho((z_n)_{n\in\mbbz})=(i_n)_{n\in\mbbz} \quad\mbox{iff}\quad (z_{n-1},z_n)\in P_{i_n}, \forall n\in\mbbz.
\] Then $\rho$ is well-defined, continuous and surjective. Moreover, $\rho\circ \hat{\sigma}=\sigma\circ\rho$, where $\sigma$ denotes the left-shift on $\{0,1\}^\mbbz$.
\end{lem}

\begin{proof}
The compactness of  $\Sigma$ follows from that of $P_0\cup P_1$. Since $P_0\cap P_1=\emptyset$, $\rho$ is well-defined. To complete the proof, we only need to show that $\rho$ is surjective, because the rest are evident. Given $\mathbf{i}=(i_n)_{n\in\mbbz}\in \{0,1\}^\mbbz$, it suffices to show that $\rho^{-1}(\mathbf{i})\ne \emptyset$. To this end, given $N\in\mbbz$, denote 
 \[
 \Sigma_{\mathbf{i},N}:=\{(z_n)_{n\in\mbbz}\in R_f^{\mbbz}: (z_{n-1},z_n)\in P_{i_n}, \forall n\le N \}.
 \]
By Lemma~\ref{lem:code block}, $\Sigma_{\mathbf{i},N}$ is compact and non-empty for any $N$. By definition, $\Sigma_{\mathbf{i},N}$ is decreasing in $N$ and $\cap_{N\in\mbbz}\Sigma_{\mathbf{i},N}=\rho^{-1}(\mathbf{i})$. The conclusion follows.
\end{proof}

\begin{proof}[Proof of Theorem~\ref{thm:continuous coboundary}]
Let $p_0:\Sigma\to R_f$ be the projection to the $0$-th coordinate. Then $p_0(\Sigma)\subset[0,3/4]\times \mbbr$, because $\tau_{i0\mathbf{j}}([0,1])\subset[0,3/4]$ holds for any $i\in \{0,1\}$ and any finite word $\mathbf{j}$. Since $[0,3/4]$ can be embedded into $\Circ$ via the map $x\mapsto x\mod 1$, we may consider $p_0$ as a continuous map from $\Sigma$ to $\Circ\times \mbbr$ from now on, and consequently $p_0\circ \hat{\sigma} = T_f^{m_f}\circ p_0$. 

Take an arbitrary minimal subshift $S$ of $\sigma:\{0,1\}^\mbbz\circlearrowleft$ with positive topological entropy, whose existence is guaranteed by Grillenberger \cite[Theorem~2.5]{Gr72}. Let $\hS\subset\rho^{-1}(S)$ be a minimal $\hat{\sigma}$-invariant compact set. Then $h_{\mathrm{top}}(\hat{\sigma}|_{\hS})\ge h_{\mathrm{top}}(\sigma|_{S})>0$, $p_0(\hS)$ is a minimal $T_f^{m_f}$-invariant compact set, and $\hat{\sigma}:\hS\circlearrowleft$ can be considered as the natural extension of $T_f^{m_f}:p_0(\hS)\circlearrowleft$. In particular, $h_{\mathrm{top}}(T_f^{m_f}|_{p_0(\hS)})>0$. It follows that for $M_f:=\cup_{k=0}^{m_f-1}T_f^k(p_0(\hS))$, $M_f$ is a minimal $T_f$-invariant compact set and $h_{\mathrm{top}}(T_f|_{M_f})>0$. Applying Lemma~\ref{lem:graph} to $M=M_f$, Theorem~\ref{thm:continuous coboundary} follows by taking $K=\pi(M_f)$.
\end{proof}

\section*{Acknowledgements}

RG would like to thank the JIUCHONG team at the University of Science and Technology of China for providing complimentary access to Eureka (an autonomous multi-agent mathematical-reasoning system) since July 2026. The first proofs of a draft version of both Theorem~\ref{thm:main} and Theorem~\ref{thm:continuous coboundary} were completed under the assistance of Eureka. BG is partially supported by the National Natural Science Foundation of China (12671092). RG is partially supported by the National Natural Science Foundation of China (12571201).

\bibliographystyle{plain}    
\bibliography{refer}

@article{GS24,
    AUTHOR = {Gao, Rui and Shen, Weixiao},
     TITLE = {Low complexity of optimizing measures over an expanding circle
              map},
   JOURNAL = {Comm. Math. Phys.},
  FJOURNAL = {Communications in Mathematical Physics},
    VOLUME = {405},
      YEAR = {2024},
    NUMBER = {10},
     PAGES = {246},
      ISSN = {0010-3616,1432-0916},
   MRCLASS = {37E10 (37D35)},
  MRNUMBER = {4805896},
       DOI = {10.1007/s00220-024-05134-z},
       URL = {https://doi.org/10.1007/s00220-024-05134-z},
}

@book {GH55,
    AUTHOR = {Gottschalk, Walter Helbig and Hedlund, Gustav Arnold},
     TITLE = {Topological dynamics},
    SERIES = {American Mathematical Society Colloquium Publications, Vol.
              36},
 PUBLISHER = {American Mathematical Society, Providence, RI},
      YEAR = {1955},
     PAGES = {vii+151},
   MRCLASS = {56.0X},
  MRNUMBER = {74810},
MRREVIEWER = {Y.\ N.\ Dowker},
}

@article {Gr72,
    AUTHOR = {Grillenberger, Christian},
     TITLE = {Constructions of strictly ergodic systems. {I}. {G}iven
              entropy},
   JOURNAL = {Z. Wahrscheinlichkeitstheorie und Verw. Gebiete},
  FJOURNAL = {Zeitschrift f\"{u}r Wahrscheinlichkeitstheorie und Verwandte
              Gebiete},
    VOLUME = {25},
      YEAR = {1972/73},
     PAGES = {323--334},
   MRCLASS = {28A65},
  MRNUMBER = {340544},
MRREVIEWER = {Karl\ Petersen},
       DOI = {10.1007/BF00537161},
       URL = {https://doi.org/10.1007/BF00537161},
}

@article {Jen06,
	AUTHOR = {Jenkinson, Oliver},
	TITLE = {Ergodic optimization},
	JOURNAL = {Discrete Contin. Dyn. Syst.},
	FJOURNAL = {Discrete and Continuous Dynamical Systems. Series A},
	VOLUME = {15},
	YEAR = {2006},
	NUMBER = {1},
	PAGES = {197--224},
	ISSN = {1078-0947},
	MRCLASS = {37D20 (28D05 37A05 37D35)},
	MRNUMBER = {2191393},
	MRREVIEWER = {Ali Tahzibi},
	DOI = {10.3934/dcds.2006.15.197},
	URL = {https://doi.org/10.3934/dcds.2006.15.197},
}

\end{document}